\documentclass[]{interact}
\usepackage{latexsym}
\usepackage{anyfontsize} 
\usepackage{tikz} 
\usetikzlibrary{cd} 
\usepackage{color}
\usepackage{hyperref}
\usepackage{url}
\usepackage{breakurl}
\newcommand{\bburl}[1]{\textcolor{blue}{\url{#1}}}

\makeatletter
\newcommand{\monthyear}[1]{%
  \def\@monthyear{\uppercase{#1}}}
\newcommand{\volnumber}[1]{%
  \def\@volnumber{\uppercase{#1}}}
\makeatother

\theoremstyle{plain}
\numberwithin{equation}{section} 
\newtheorem{thm}{Theorem}[section] 
\newtheorem{theorem}[thm]{Theorem}

\newtheorem{lemma}[thm]{Lemma}
\newtheorem{corollary}[thm]{Corollary}

\theoremstyle{definition}
\newtheorem{definition}[thm]{Definition}
\newtheorem{example}[thm]{Example}

\theoremstyle{remark}

\newtheorem{remark}[thm]{Remark}

\numberwithin{table}{section} 
\numberwithin{figure}{section}

\begin{document}

\monthyear{Month Year}
\volnumber{Volume, Number}
\setcounter{page}{1}

\title{The Longest Game in the Zeckendorf Game}

\author{
\name{Nico Alberti\textsuperscript{a}, Liwen Cao\textsuperscript{b}, Naida Gavranovi\'c\textsuperscript{b}, Azmera Gebre\textsuperscript{c}, Steven J. Miller\textsuperscript{c}, Mateo Palomares\textsuperscript{d}, Devayani Pradhan\textsuperscript{d}, and Emily Upton\textsuperscript{e}\thanks{Email addresses: \href{mailto:shiauliren@gmail.com}{\nolinkurl{shiauliren@gmail.com}} (N. Alberti), \href{mailto:lc2007@cam.ac.uk}{\nolinkurl{lc2007@cam.ac.uk}} (L. Cao), \href{mailto:naida.gavranovic@gmail.com}{\nolinkurl{naida.gavranovic@gmail.com}} (N. Gavranovi\'c), \href{mailto:a.gebre0813@gmail.com}{\nolinkurl{a.gebre0813@gmail.com}} (A. Gebre), \href{mailto:sjm1@williams.edu}{\nolinkurl{sjm1@williams.edu}} (S. J. Miller), \href{mailto:mateop@umich.edu}{\nolinkurl{mateop@umich.edu}} (M. Palomares), \href{mailto:pradhand@umich.edu}{\nolinkurl{pradhand@umich.edu}} (D. Pradhan), \href{mailto:emilyupton220@gmail.com}{\nolinkurl{emilyupton220@gmail.com}} (E. Upton).}}
\affil{\textsuperscript{a}Department of Mathematics, Virginia Polytechnic Institute and State University, Blacksburg, VA USA;
       \textsuperscript{b}Department of Mathematics, University of Cambridge, Cambridge, United Kingdom;
       \textsuperscript{c}Department of Mathematics, Williams College, Williamstown, MA USA;
       \textsuperscript{d}Department of Mathematics, University of Michigan, Ann Arbor, MI USA;
       \textsuperscript{e}Department of Mathematics, University of Rhode Island, Kingston, RI USA}
}

\maketitle

{\bf Article type}: research 
\bigskip

\begin{abstract}
Every positive integer $n$ has a unique Zeckendorf decomposition as a sum of distinct, non-adjacent Fibonacci numbers ($F_1 = 1$, $F_2 = 2$, and $F_{k+1} = F_k + F_{k-1}$ for $k \ge 2$). In the Zeckendorf Game introduced by Baird-Smith, Epstein, Flint, and Miller, two players start with $n$ coins in box $F_1$ and alternate applying combining moves ($F_{i-1} + F_i \to F_{i+1}$ for $i > 1$, or $2F_1 \to F_2$) and splitting moves ($2F_i \to F_{i-2} + F_{i+1}$ for $i > 2$, or $2F_2 \to F_1 + F_3$). Every game terminates at the Zeckendorf decomposition of $n$, with the last legal move winning.

We investigate the structure of maximum-length Zeckendorf games on $n$ coins. First, we prove that all longest games share the same combining vector---and consequently the exact same multiset of combining and splitting moves---providing a counterpart to the known uniqueness result for shortest games. Second, we show that every longest game naturally factors through the lazy Fibonacci decomposition of $n$, enabling us to derive explicit closed-form formulas for both the maximum game length $L^{\max}(n)$ and its combining vector directly from the block structure of the lazy decomposition.
\end{abstract}



\section{Introduction}

Every positive integer $n$ admits two canonical representations as a sum of distinct Fibonacci numbers, indexed by $F_1 = 1$, $F_2 = 2$, and $F_{k+1} = F_k + F_{k-1}$ for $k \ge 2$ (omitting the repeated $1$ to ensure uniqueness). At one extreme is the greedy \emph{Zeckendorf decomposition}, which uses as few summands as possible by forbidding consecutive Fibonacci numbers; this representation was established by Lekkerkerker \cite{Lek52} and popularized by Zeckendorf \cite{Zec72}, and Daykin \cite{Day60} proved that the Fibonacci sequence is uniquely characterized by this property. At the other extreme is the dual \emph{lazy} (or maximal) Fibonacci decomposition studied by Brown \cite{Brown1965} and Carlitz \cite{Car68}, which maximizes the number of summands by forbidding consecutive missing terms. Beyond existence and uniqueness, the statistical behavior of these representations has also been extensively analyzed, including Gaussian limiting laws for the number of summands in Zeckendorf decompositions \cite{KKMW11} and their generalizations to positive linear recurrence sequences \cite{MillerWang2014}.

Motivated by Zeckendorf's theorem, Baird-Smith, Epstein, Flint, and Miller \cite{BairdSmith2020TheZeckGame} introduced the \emph{Zeckendorf Game}, a two-player combinatorial game in which players start with $n$ copies of $F_1$ and alternate applying combining and splitting moves derived from the Fibonacci recurrence until no legal moves remain. They proved that every game terminates at the Zeckendorf decomposition of $n$ and that Player~2 has a winning strategy for all $n > 2$. A central line of inquiry since then has been the study of extremal game lengths. For shortest games, Baird-Smith et al.~\cite{BairdSmith2020TheZeckGame} established the exact minimum length $L^{\min}(n) = n - Z(n)$ (where $Z(n)$ is the number of Zeckendorf summands of $n$), and Cheigh et al.~\cite{CheighEtAl2025} showed that every shortest game uses the same multiset of combining moves. For longest games, the initial $O(n \log n)$ upper bound of \cite{BairdSmith2020TheZeckGame} was sharpened to a linear bound in $n$ by Li et al.~\cite{LiEtAl2020} via deterministic play, and further refined by Cusenza et al.~\cite{CusenzaEtAl2022}, who proved that a maximum-length game is always achieved by prioritizing splitting moves and $2F_1 \to F_2$ whenever available.

In parallel, the Zeckendorf Game has been extended in several directions, including generalizations to positive linear recurrence sequences \cite{BairdSmith2019TheGen, MillerSosisYe2022} and rule variations such as the Reversed \cite{BattermanEtAl2023}, Accelerated \cite{GarciaFernandezsesmaEtAl2024}, Black Hole \cite{CashmanEtAl2026HRJ, CashmanEtAl2026FQ}, and Ordered \cite{bortnovskyi2026} Zeckendorf Games---the latter exhibiting quadratic maximal game lengths. Most closely related to our work, Alberti et al.~\cite{AlbertiEtAlVOZG} introduced the \emph{lazy Fibonacci game}, which restricts play to splitting moves and $2F_1 \to F_2$, proving that it always terminates at the lazy Fibonacci decomposition of $n$ in a fixed number of moves $L_{\mathrm{lazy}}(n)$.

Despite the algorithmic characterization of longest games in \cite{CusenzaEtAl2022}, an explicit closed-form expression for $L^{\max}(n)$ and a structural description of the moves used in all longest games have remained open. We resolve both questions. First, we prove that all longest Zeckendorf games on $n$ share the same combining vector (and hence the same multiset of moves), providing a direct counterpart to the uniqueness result for shortest games. Second, we show that every longest game naturally factors through the lazy Fibonacci decomposition of $n$, allowing us to derive explicit formulas for both $L^{\max}(n)$ and the exact combining vector directly from the block structure of the lazy decomposition.

This paper is a companion to \cite{AlbertiEtAlVOZG},
in which we study the variants of Zeckendorf games. For consistency, the two papers share
some introductory material, definitions, and notations.

We describe the two-player Zeckendorf Game as in \cite{BairdSmith2020TheZeckGame} but in terms of coins and boxes.

\begin{definition}[The Zeckendorf Game]
At the beginning of the game, there are $n$ indistinguishable coins in box $F_1$. On each turn, a player performs one of the following moves.
\begin{enumerate}
\item \textbf{Combining.} If there are coins in consecutive boxes $F_{i-1}$ and $F_i$ (for $i > 1$), a player may remove them and place one coin in $F_{i+1}$: $F_{i-1} + F_i \to F_{i+1}$.
\item \textbf{Splitting.} If two coins occupy the same box $F_i$ (for $i > 2$), a player may remove them and place one coin in each of $F_{i-2}$ and $F_{i+1}$: $2F_i \to F_{i-2} + F_{i+1}$.
\end{enumerate}
The boundary cases are: two coins in $F_1$ may be replaced by one coin in $F_2$ ($2F_1 \to F_2$), and two coins in $F_2$ may be replaced by one coin in $F_1$ and one in $F_3$ ($2F_2 \to F_1+F_3$). These are classified as a combining move and a splitting move, respectively.

The game ends when no legal move remains, and the player who makes the final legal move wins.
Note that these moves follow from the Fibonacci recurrence relation.
\end{definition}

\begin{remark}[Coins carry value]
We can think of a coin in box $F_i$ as carrying \emph{value} $F_i$. Both types of move conserve total value: $F_{i-1}+F_i = F_{i+1}$ for combining, and $2F_i = F_{i-2}+F_{i+1}$ for splitting. Consequently, every state reachable from the initial $n$ coins in $F_1$ represents the same integer $n$.
\end{remark}

To state our main results precisely, we index the legal moves as follows.
The combining moves are
\begin{equation}
C_1:\quad 2F_1 \longrightarrow F_2,
\qquad\text{and}\qquad
C_i:\quad F_{i-1} + F_i \longrightarrow F_{i+1} \quad (i \ge 2),
\end{equation}
while the splitting moves are
\begin{equation}
S_2:\quad 2F_2 \longrightarrow F_1 + F_3,
\qquad\text{and}\qquad
S_j:\quad 2F_j \longrightarrow F_{j-2} + F_{j+1} \quad (j \ge 3).
\end{equation}
For a completed Zeckendorf game starting with $n$ coins, we let $\mathrm{MC}_i$ and $\mathrm{MS}_i$ denote the total numbers of moves $C_i$ and $S_j$, respectively. We write $L$ for the total length of the game,
$L^{\min}$ and $L^{\max}$ for the lengths of a shortest
and a longest game on $n$, respectively, and $T$ for the largest Fibonacci index appearing in the Zeckendorf decomposition of $n$, setting $r = T - 1$.

We begin by recalling the foundational result of Baird-Smith et al.~\cite{BairdSmith2020TheZeckGame} and the longest algorithm of Cusenza et al.~\cite{CusenzaEtAl2022}.

\begin{theorem}
For every positive integer $n$, every Zeckendorf game starting
with $n$ coins in box $F_1$ terminates after finitely many moves
at the Zeckendorf decomposition of $n$.
\end{theorem}

\begin{definition}[Longest algorithm {\cite{CusenzaEtAl2022}}]
Let $s$ be a nonterminal state of the Zeckendorf game. The
\emph{longest algorithm} chooses a legal move according to the
following priority rules.
\begin{enumerate}
    \item If a splitting move or a $C_1$ move is legal, perform
    any available splitting move or $C_1$.

    \item If no splitting move and no $C_1$ move is legal, perform
    the legal combining move $C_i$ having the smallest possible
    index $i$.
\end{enumerate}
\end{definition}

\begin{theorem}[\cite{CusenzaEtAl2022}, Theorem 1.2]
\label{thm:longest_algorithm}
For any $n \in \mathbb{N}$, every game obtained by applying
the longest algorithm to the initial state $nF_1$ achieves
the maximum possible length of a Zeckendorf game on $n$.
\end{theorem}

From the existing results, we know how to obtain a longest
Zeckendorf game on $n$. Motivated by the uniqueness of the
multiset of moves in the shortest game, we seek to establish
an analogous result for the longest game. We first show that
the combining vector is independent of the choice of the
longest game.

\begin{theorem}[Uniqueness of the longest-game combining vector]
\label{thm:intro-longest-uniqueness}
For each positive integer $n$, all longest Zeckendorf games
starting from $n$ copies of $F_1$ have the same combining vector
$(\mathrm{MC}_1,\mathrm{MC}_2,\ldots)$.
\end{theorem}

The significance of the above theorem is that it reduces
the study of the combining vector across all longest games
to that of a single game generated by the longest algorithm.
This reduction allows us to establish a connection between
the longest game and the lazy Fibonacci decomposition of $n$,
analogous to the connection between the shortest game and
the Zeckendorf decomposition of $n$. Through this connection,
we obtain explicit expressions for both the length of the
longest game and its combining vector.

\begin{definition}
\label{def:lazy-decomposition}
Let $n\geq1$. A \emph{lazy Fibonacci decomposition} of $n$
is an expression
\begin{equation}
n \ = \ \sum_{i=1}^{t}\lambda_iF_i,
\end{equation}
where
\begin{equation}
\lambda_i\in\{0,1\},\qquad \lambda_t \ = \ 1,
\end{equation}
and
\begin{equation}
\lambda_i+\lambda_{i+1}\geq1
\qquad\text{for every }1\leq i<t.
\end{equation}
Equivalently, the finite binary word
$\lambda_1\lambda_2\cdots\lambda_t$
contains no two consecutive zeros. Consecutive ones are permitted.
\end{definition}

\begin{theorem}[Length of the longest Zeckendorf game]
\label{thm:intro-block-formula}
Write the lazy Fibonacci decomposition of $n$ as
\[
\lambda_1\lambda_2\cdots\lambda_t
\ = \
0^\varepsilon 1^{\ell_1}0\,1^{\ell_2}0
\cdots 0\,1^{\ell_s},
\qquad
\varepsilon\in\{0,1\},
\]
where $1^{\ell_j}$ denotes a block of $\ell_j$ consecutive
ones. Let $L_{\mathrm{lazy}}(n)$ denote the length of the
lazy Fibonacci game of $n$.

If every $\ell_j=1$, then
\[
L^{\max}(n) \ = \ L_{\mathrm{lazy}}(n).
\]
Otherwise, letting
\[
p \ = \ \min\{j:\ell_j\geq2\},
\]
we have
\[
L^{\max}(n)
\ = \
L_{\mathrm{lazy}}(n)
+
\left\lfloor\frac{\ell_p^2}{4}\right\rfloor
+
\sum_{j=p+1}^{s}
\left\lfloor\frac{(\ell_j+1)^2}{4}\right\rfloor.
\]
\end{theorem}

\begin{corollary}[Combining vector of the longest game]
\label{cor:longest-combining-vector}
Using the notation of Theorem~\ref{thm:intro-block-formula},
the combining vector of any longest Zeckendorf game on $n$
is given by
\[
\mathrm{MC}_1 \ = \ n-\sum_{j=1}^{s}\ell_j.
\]
If every $\ell_j=1$, then $\mathrm{MC}_i=0$ for all $i\geq2$.
Otherwise, letting
\[
p \ = \ \min\{j:\ell_j\geq2\},
\]
we have
\[
\mathrm{MC}_{a_p+1}
\ = \
\left\lfloor\frac{\ell_p}{2}\right\rfloor,
\qquad
\mathrm{MC}_{a_j}
\ = \
\left\lceil\frac{\ell_j}{2}\right\rceil
\quad (j>p),
\]
where
\[
a_j \ = \ 1+\varepsilon+\sum_{k=1}^{j-1}(\ell_k+1).
\]
All remaining $\mathrm{MC}_i$, for $i\geq2$, are zero.
\end{corollary}

Taken together, these results provide a complete description of
the multiset of moves and the length of any longest Zeckendorf
game on $n$, while revealing how both arise naturally from the
lazy Fibonacci decomposition of $n$.
These results are proved in Section~\ref{sec:longest-games}.

\section{Uniqueness and Length of the Longest Zeckendorf Game}
\label{sec:longest-games}

The shortest Zeckendorf game has been thoroughly investigated. In particular, it is known that every shortest game has the same
multiset of combining moves, and its exact length can be expressed in terms of the final Zeckendorf decomposition, as proven in \cite{BairdSmith2020TheZeckGame} and \cite{CheighEtAl2025}. We now establish analogous results for the longest Zeckendorf game.

\subsection{Uniqueness of the longest-game family}

\begin{definition}
For a complete Zeckendorf game $G$, let $\mathbf C(G) = (\mathrm{MC}_1, \mathrm{MC}_2, \ldots)$ denote its combining vector. The \emph{family} of $G$ is the set of all complete Zeckendorf games having the same combining vector as $G$:
\[
\mathcal F(G) \ := \ \left\{ H : \mathbf C(H) \ = \ \mathbf C(G) \right\}.
\]
We denote by $\mathcal F_A$ the family containing the longest game obtained by applying the longest algorithm from the initial state.
\end{definition}

\begin{remark}
Two Zeckendorf games of the same length need not belong to
the same family. For example, consider the following two
games on $n=6$:
\[
G_1:\quad C_1,C_1,C_1,S_2,C_3,
\]
\[
G_2:\quad C_1,C_1,C_2,C_2,S_3.
\]
Both games have length five, but their combining vectors are
$(3,0,1,0,\ldots)$ and $(2,2,0,0,\ldots)$, respectively.
Thus, they belong to distinct families.
\end{remark}

One of the main goals of this section is to show that all
longest Zeckendorf games belong to a single family. Introducing
families allows us to study longest games collectively without
assuming this uniqueness in advance. Throughout the proof, we
make extensive use of the longest algorithm, with particular
emphasis on its behavior on binary states. The importance of
binary states arises naturally from the fact that the longest
algorithm prioritizes splitting moves, and it is precisely at
binary states that a combining move is necessary to continue
the game. We therefore begin by establishing several auxiliary
lemmas concerning binary states that will be used in the proof
of uniqueness.

\begin{lemma}[Shortest paths from binary states]
\label{lem:binary-shortest-path}
Let $s_1$ be a binary state of the Zeckendorf game, and let $s_2$
be any state reachable from $s_1$. Then every shortest path from
$s_1$ to $s_2$ consists exclusively of combining moves.
\end{lemma}

\begin{proof}
Let $Q$ be a shortest path from $s_1$ to $s_2$, and suppose,
for contradiction, that $Q$ contains a splitting move. Consider
the first splitting move $S_{i+1}$ in $Q$.

Since $s_1$ is binary and all preceding moves are combining
moves, at least one of the two coins in box $F_{i+1}$ consumed
by $S_{i+1}$ must have been produced by a preceding combining
move $C_i$. Note that $i \geq 2$, since $C_1$ cannot be played
from a binary state before any splitting move has occurred.

Choose such a move $C_i$ whose resulting coin survives until
$S_{i+1}$. Omitting this move leaves the two coins $F_{i-1}$
and $F_i$ available without affecting the legality of any
intervening moves, since none of them consumes the chosen coin.
We may then replace $S_{i+1}$ with $C_{i+1}$, since the sequence
\[
F_{i-1}+F_i+F_{i+1}
\xrightarrow{C_i}
2F_{i+1}
\xrightarrow{S_{i+1}}
F_{i-1}+F_{i+2}
\]
has the same resulting state as the single move
\[
F_{i-1}+F_i+F_{i+1}
\xrightarrow{C_{i+1}}
F_{i-1}+F_{i+2}.
\]

All subsequent moves remain unchanged. Thus, we obtain a legal
path from $s_1$ to $s_2$ of length $|Q|-1$, contradicting the
minimality of $Q$.

Therefore, every shortest path from $s_1$ to $s_2$ consists
exclusively of combining moves.
\end{proof}

To track the evolution of binary states under the longest algorithm, it is convenient to represent a binary configuration $\sum_{i \ge 1} a_i F_i$ ($a_i \in \{0,1\}$) as a binary word $a_1 a_2 \cdots a_m$, ordered from left to right by increasing Fibonacci index. In this notation, a combining move $C_{i+1}$ replaces a factor $110$ (at indices $i, i+1, i+2$) with $001$, while a splitting move $S_j$ replaces $0020$ with $1001$. Intuitively, applying the longest algorithm to a contiguous block $1^\ell 0$ of $\ell \ge 2$ ones triggers a rightward wave: a single combining move at the left edge creates a $2$ that cascades across the block via splitting moves, peeling off two coins at a time and depositing a carry coin into the trailing zero. The next two lemmas formalize this local behavior for a single block and for a chain of blocks separated by single zeros.

\begin{lemma}[Evolution of a single block]
\label{lem:single-block}
Let $1^\ell0$ be a block of $\ell\geq2$ ones followed by a zero.
Applying the longest algorithm gives
\[
1^\ell0
\longrightarrow
1^{\ell-2}001
\longrightarrow
1^{\ell-4}00101
\longrightarrow\cdots
\longrightarrow Z_\ell,
\]
where, for $r\geq1$,
\[
Z_{2r} \ = \ 00(10)^{r-1}1,
\qquad
Z_{2r+1} \ = \ 100(10)^{r-1}1.
\]
\end{lemma}

The proof is deferred to Appendix~\ref{app:longest-algorithm}.

For convenience, write
\[
Z_\ell \ = \ \widehat Z_\ell 1,
\]
so that $\widehat Z_\ell$ is obtained by deleting the final
$1$ from $Z_\ell$.

\begin{lemma}[Evolution of a group of blocks]
\label{lem:single-group}
Consider a group of blocks of ones
\[
1^{\ell_1}0\,1^{\ell_2}0\cdots1^{\ell_s}00,
\qquad \ell_j\geq1.
\]
Let $p$ be the first index for which $\ell_p\geq2$, and write
\[
W \ = \ 1^{\ell_1}0\cdots1^{\ell_{p-1}}0,
\]
where $W$ is the empty word if $p=1$.

If $p<s$, applying the longest algorithm gives
\[
\begin{aligned}
&W\,1^{\ell_p}0\,1^{\ell_{p+1}}0\cdots1^{\ell_s}00\\
&\longrightarrow
W\,\widehat Z_{\ell_p}1^{\ell_{p+1}+1}0
\cdots1^{\ell_s}00\\
&\longrightarrow
W\,\widehat Z_{\ell_p}\widehat Z_{\ell_{p+1}+1}
1^{\ell_{p+2}+1}0\cdots1^{\ell_s}00\\
&\hspace{1cm}\vdots\\
&\longrightarrow
W\,\widehat Z_{\ell_p}
\widehat Z_{\ell_{p+1}+1}\cdots
\widehat Z_{\ell_{s-1}+1}Z_{\ell_s+1}0.
\end{aligned}
\]

If $p=s$, then
\[
W\,1^{\ell_p}00
\longrightarrow
W\,Z_{\ell_p}0.
\]

If every $\ell_j=1$, no move is available in the group.
\end{lemma}

The proof is deferred to Appendix~\ref{app:longest-algorithm}.

With these auxiliary results in place, we now turn to proving
that all longest Zeckendorf games belong to a single family.

\begin{lemma}
\label{lem:longest-continuation}
Let $G$ be any longest Zeckendorf game, and let $s$ be a state that
occurs in $G$. Suppose that, from the state $s$ onward, we apply the longest
algorithm and obtain a complete game $H$.

Then $H$ belongs to the same family as $G$.
\end{lemma}

The proof of Lemma~\ref{lem:longest-continuation} proceeds by a greedy exchange argument. Assuming for contradiction that applying the longest algorithm from $s$ leads to a different family $\mathcal{F}_H \neq \mathcal{F}_G$, we select a game $G' \in \mathcal{F}_G$ that agrees with $H$ on the longest possible prefix of $k$ moves and examine their first point of divergence. The argument splits into two regimes depending on the prescribed move $a$ of the longest algorithm: if $a$ is a splitting move or $C_1$, local move-reordering shows that failing to play $a$ (or disabling it with a combining move) strictly shortens the game; if no such move is available, the board is binary and decomposes into independent groups separated by at least two consecutive zeros, within each of which any deviation from the leftmost eligible combining move again forfeits at least one move.

\begin{proof}
Suppose, for contradiction, that $H$ does not belong to the same
family as $G$.

Let $\mathcal F_G$ denote the family of $G$, and let $\mathcal F_H$ denote the family of $H$. By assumption,
\[
\mathcal F_G \neq \mathcal F_H.
\]
By Theorem~\ref{thm:longest_algorithm} \cite[Theorem~1.2]{CusenzaEtAl2022}, applying the longest algorithm from
any state in any longest Zeckendorf game always results in another
longest game. Since the
prefix of $H$ up to the state $s$ agrees with the corresponding prefix
of $G$, it follows that $H$ is itself a longest game.

Among all games in the family $\mathcal F_G$, choose a game
\[
G'\in\mathcal F_G
\]
whose move sequence agrees with the move sequence of $H$ for the
largest possible number of initial moves.

Suppose that the first $k$ moves of $G'$ and $H$ agree, but that their
$(k+1)$\textsuperscript{st} moves differ. Note that $k$ is at least as large as the number of moves needed to obtain state $s$, by assumption.

Let $a$ be the $(k+1)$\textsuperscript{st} move of $H$, and let $b$ be the $(k+1)$\textsuperscript{st} move of $G'$. The two games reach the same state after their first $k$ moves. Since
$H$ follows the longest algorithm from this state onward, the move
$a$ is the move prescribed there by the longest algorithm.

We claim that there is a longest game in the family $\mathcal F_G$
whose first $k$ moves agree with those of $G'$ and whose $(k+1)$\textsuperscript{st} move is $a$.

Consider the moves following the common state after $k$ moves in $G'$. If $a$ appears as a move and
commutes with the moves played before it, then it may be moved to the
$(k+1)$\textsuperscript{st} position. This changes only the order of the moves and hence
does not change the combining vector. The resulting game therefore
remains in $\mathcal F_G$ and is still a longest game.

Assume, therefore, that either $a$ is not played in $G'$, or $a$ is played in $G'$ but fails to commute with some earlier move after the common state.

First suppose that $a$ is a splitting move or $C_1$. In either case, since $a$ is available at the common state, there must be a first later move in $G'$ that consumes at least one of the coins required for $a$ (either disabling $a$ or preventing it from commuting forward).

There are two possible local configurations, according to which coin
used by the split (or $C_1$) is removed. In each configuration, the local
calculation shows that applying the split first leaves the relevant
coins available and gives a continuation with strictly more moves
than the continuation in which the combining move is performed first.

Indeed, writing the coin counts in the relevant consecutive boxes
$(F_{i-2}, F_{i-1}, F_i, F_{i+1})$ from left to right, the two
possibilities are of the schematic forms
\[
(0,1,2,0)
\longrightarrow
(0,0,1,1),
\]
and
\[
(0,1,2,0)
\longrightarrow
(1,1,0,1)
\longrightarrow
(0,0,1,1).
\]

Similarly,
\[
(0,0,2,1,0)
\longrightarrow
(0,0,1,0,1),
\]
and
\[
(0,0,2,1,0)
\longrightarrow
(1,0,0,2,0)
\longrightarrow
(1,1,0,0,1)
\longrightarrow
(0,0,1,0,1).
\]
In both cases, performing the combining move before the available
split eliminates a move that could otherwise have been played. We next show that the same conclusions hold for $a = C_1$ and $a = S_2$:
\[
(0,2,1,0)
\longrightarrow
(0,1,0,1),
\]
which consists of fewer moves than
\[
(0,2,1,0)
\longrightarrow
(1,0,2,0)
\longrightarrow
(2,0,0,1)
\longrightarrow
(0,1,0,1);
\]
similarly,
\[
(1,2,0)
\longrightarrow
(0,1,1),
\]
and
\[
(1,2,0)
\longrightarrow
(2,0,1)
\longrightarrow
(0,1,1);
\]
and finally,
\[
(2,1,0)
\longrightarrow
(1,0,1),
\]
and
\[
(2,1,0)
\longrightarrow
(0,2,0)
\longrightarrow
(1,0,1).
\]

Thus the continuation in $G'$ could be replaced by a strictly longer
continuation, contradicting the assumption that $G'$ is a longest
game. Therefore, if $a$ is a splitting move or $C_1$, it must commute with every move preceding it after the common prefix; by the maximality of $k$, no such move $a$ can exist.
It follows that $a$ cannot be a splitting move or $C_1$. Since the longest
algorithm plays splitting moves or $C_1$ whenever possible, no
such move is available at the common state. Consequently, if we write the
current state of the game as
\[
\sum_{i\geq 1} a_i F_i,
\]
then each $a_i$ is either $1$ or $0$. We define a block of ones to be a
maximal interval of consecutive indices $[u,v]$ such that $a_l=1$
for every $l\in[u,v]$, with $a_{u-1}=a_{v+1}=0$, where we take
$a_0=0$.

If $a_m=a_{m+1}=0$, then the descendants of the coins initially
in boxes $F_1,\ldots,F_{m-1}$ never interact with the descendants
of the coins initially in boxes $F_{m+2},F_{m+3},\ldots$.

This follows from the identity for the sum of consecutive Fibonacci numbers,
\[
\sum_{i=1}^{m-1}F_i \ = \ F_{m+1}-2.
\]
Consequently, by conservation of value, the coins initially in
boxes $F_1,\ldots,F_{m-1}$ cannot on their own produce a coin
in box $F_{m+1}$ or higher.

On the other hand, since the current state is binary, by
Lemma~\ref{lem:binary-shortest-path}, every state reachable
from the coins initially in boxes $F_{m+2},F_{m+3},\ldots$
can be obtained using combining moves alone. Since combining
moves always produce coins in boxes of strictly higher index
than those of the consumed coins, no such state can contain
a coin in box $F_{m+1}$ or lower.

Thus, before any interaction between the two groups, the box
$F_{m+1}$ must remain empty. Since an interaction between the
two groups would require coins in adjacent boxes or in the
same box, no such interaction can occur. Consequently, the
box $F_{m+1}$ remains empty throughout the rest of the game,
and moves belonging to the two subgames commute. Hence, when
two blocks of ones after the common state have at least two
zeros between them, the moves played on them are entirely
independent.

We define a \emph{group} to be a maximal sequence of consecutive blocks of ones in which adjacent blocks are separated by a single zero. Since
distinct groups are independent, moves belonging to distinct groups
commute. We now show that within each group, the longest algorithm
must be followed to obtain a longest game.

First, within a block of ones, playing a combining move other than the
least possible combining move cannot yield a longest game, as illustrated
by the following two sequences:
\[
\begin{array}{rcl}
(\ldots,1,1,1,z,\ldots)
&\xrightarrow{\ C\ }&
(\ldots,1,0,0,z+1,\ldots),\\[6pt]
(\ldots,1,1,1,z,\ldots)
&\xrightarrow{\ C\ }&
(\ldots,0,0,2,z,\ldots)
\xrightarrow{\ S\ }
(\ldots,1,0,0,z+1,\ldots).
\end{array}
\]
Both sequences reach the same state, but the latter contains one
additional move.

Consider now the least possible combining move in a block of ones
$[i_s,i_{s+t}]$ that is not the leftmost eligible block of its
group. Let $\ell=t+1\geq 2$ denote the length of this block, and
write the current state as
\[
\underbrace{T}_{\text{preceding blocks}}
\,0\,
\underbrace{1^\ell}_{\text{chosen block}}
\,0K.
\]

Suppose that this combining move is played first. By the continuation
result of \cite{CusenzaEtAl2022}, we may apply the longest algorithm
afterward. The algorithm first exhausts the splitting moves
generated by this combining move and then returns to the preceding blocks.

By Lemma~\ref{lem:single-group} in
Appendix~\ref{app:longest-algorithm}, processing the preceding
blocks eventually places a coin in the zero immediately to the
left of the chosen block. Let $q$ denote the number of moves
required to reach this point, and let $T'$ denote the resulting
configuration of the preceding boxes.

Since the initial combining move and its subsequent splitting moves
do not affect the preceding boxes, we may compare the following
two sequences.

\medskip
\noindent\textit{Case 1: The combining move in the later block is played first.}
\[
\begin{aligned}
T0\,1^\ell\,0K
&\xrightarrow{\ \ell-1\text{ moves}\ }
T0\,1^{\ell-2}\,001K\\[6pt]
&\xrightarrow{\ q\text{ moves}\ }
T'1^{\ell-1}\,001K.
\end{aligned}
\]

\noindent\textit{Case 2: The longest algorithm is followed from the beginning.}
\[
\begin{aligned}
T0\,1^\ell\,0K
&\xrightarrow{\ q\text{ moves}\ }
T'1^{\ell+1}\,0K\\[6pt]
&\xrightarrow{\ \ell\text{ moves}\ }
T'1^{\ell-1}\,001K.
\end{aligned}
\]

In both cases, processing a block of $r\geq 2$ ones consists
of one combining move followed by $r-2$ splitting moves.
Thus, the two sequences reach exactly the same state, but
their lengths are
\[
\begin{aligned}
L_1 &\ = \ q+\ell-1,\\
L_2 &\ = \ q+\ell \ = \ L_1+1.
\end{aligned}
\]
Appending the same remaining continuation to both sequences, the second
yields a strictly longer game, contradicting the assumption that the
premature combining move belongs to a longest game.

Hence, within each group, every longest continuation must begin
with the least possible combining move in the leftmost eligible block.

Since $a \neq b$, the moves $a$ and $b$ must be the least-index combining moves in distinct groups of blocks of ones. Because distinct groups are independent, $a$ and $b$ commute.

This contradicts the maximality of $k$, since $G'$ was chosen from
$\mathcal F_G$ to agree with $H$ for the largest possible number of
initial moves.

Hence our assumption that $H$ belongs to a different family is false.
Therefore,
\[
H\in\mathcal F_G.\qedhere
\]
\end{proof}

\begingroup
\newtheorem*{restatedthm}
  {Theorem \ref{thm:intro-longest-uniqueness}}
\begin{restatedthm}
For each positive integer $n$, all longest Zeckendorf games
starting from $n$ copies of $F_1$ have the same combining vector
$(\mathrm{MC}_1,\mathrm{MC}_2,\ldots)$.
\end{restatedthm}
\endgroup

\begin{proof}
Let $G_{\mathrm{alg}}$ be the longest game obtained by applying the
longest algorithm from the initial state, and let
\[
\mathcal F_A \ = \ \mathcal F(G_{\mathrm{alg}})
\]
be its family.

Let $G$ be any longest Zeckendorf game. Apply
Lemma~\ref{lem:longest-continuation} to $G$, with
$s$ equal to the initial state. The game obtained by applying the
longest algorithm from $s$ is precisely $G_{\mathrm{alg}}$. Therefore
Lemma~\ref{lem:longest-continuation} gives
\[
\mathcal F(G) \ = \ \mathcal F_A.
\]
Since $G$ was arbitrary, every longest Zeckendorf game belongs to the
same family $\mathcal F_A$. Hence all longest Zeckendorf games have the
same combining vector.
\end{proof}

\subsection{Exact length and combining vector via the lazy decomposition}

Theorem~\ref{thm:intro-longest-uniqueness} shows that the combining vector of a longest Zeckendorf game is uniquely determined. By the move-count invariants established in \cite{AlbertiEtAlVOZG}, the number of splitting moves $\mathrm{MS}_j$ at every index is uniquely determined by the combining vector and $n$; consequently, every longest Zeckendorf game on $n$ uses the exact same multiset of moves.

More importantly, uniqueness allows us to compute both $L^{\max}(n)$ and the combining vector by analyzing a single canonical play: the game produced by the longest algorithm. By definition, the longest algorithm naturally separates into two phases. In the first phase, it performs only $C_1$ and splitting moves $S_j$ until none remain---which is precisely the \emph{lazy Fibonacci game} of \cite{AlbertiEtAlVOZG}---terminating at the lazy Fibonacci decomposition of $n$. Because this decomposition contains no two consecutive zeros, all of its blocks of ones form a single group. In the second phase, the longest algorithm resolves this single group from left to right via Lemma~\ref{lem:single-group}, converting the lazy decomposition into the Zeckendorf decomposition.

\begingroup
\theoremstyle{definition}
\newtheorem*{restateddef}{Definition \ref{def:lazy-decomposition}}
\begin{restateddef}[Lazy Fibonacci decomposition]
Let $n\geq1$. A \emph{lazy Fibonacci decomposition} of $n$ is an expression
\[
n \ = \ \sum_{i=1}^{t}\lambda_iF_i,
\]
where $\lambda_i\in\{0,1\}$, $\lambda_t = 1$, and $\lambda_i+\lambda_{i+1}\geq1$ for every $1\leq i<t$. Equivalently, the finite binary word $\lambda_1\lambda_2\cdots\lambda_t$ contains no two consecutive zeros.
\end{restateddef}
\endgroup

\begin{lemma}
The lazy Fibonacci decomposition of a number exists and is unique.
\end{lemma}

\begin{proof}
See \cite[Theorem 1]{Brown1965}.
\end{proof}

\begin{lemma}
Suppose the Zeckendorf game begins with $n$ copies of $F_1$ and
only moves of type $C_1$ and $S_i$ are played. When no such moves are
available, the resulting state is the lazy Fibonacci decomposition of
$n$.
\end{lemma}

\begin{proof}
See \cite[Theorem 1.10]{AlbertiEtAlVOZG}.
\end{proof}

\begingroup
\theoremstyle{plain}
\newtheorem*{restatedlength}{Theorem \ref{thm:intro-block-formula}}
\begin{restatedlength}[Length of the longest Zeckendorf game]
Write the lazy Fibonacci decomposition of $n$ as
\[
\lambda_1\lambda_2\cdots\lambda_t
\ = \
0^\varepsilon 1^{\ell_1}0\,1^{\ell_2}0
\cdots 0\,1^{\ell_s},
\qquad
\varepsilon\in\{0,1\},
\]
where $1^{\ell_j}$ denotes a block of $\ell_j$ consecutive
ones. Let $L_{\mathrm{lazy}}(n)$ denote the length of the
lazy Fibonacci game of $n$.

If every $\ell_j=1$, then
\[
L^{\max}(n)
\ = \
L_{\mathrm{lazy}}(n).
\]
Otherwise, letting
\[
p \ = \ \min\{j:\ell_j\geq2\},
\]
we have
\[
L^{\max}(n)
\ = \
L_{\mathrm{lazy}}(n)
+
\left\lfloor\frac{\ell_p^2}{4}\right\rfloor
+
\sum_{j=p+1}^{s}
\left\lfloor\frac{(\ell_j+1)^2}{4}\right\rfloor.
\]
\end{restatedlength}
\endgroup

\begin{remark}
The length of the longest Zeckendorf game can also be expressed
directly in terms of the coefficients of the lazy Fibonacci
decomposition. Set $\lambda_{t+1}=0$ and define
\[
f_k \ = \ \sum_{i=1}^{k}\prod_{r=i}^{k}\lambda_r.
\]
Then $f_k$ counts the number of consecutive ones ending at
index $k$. Let
\[
q \ = \ \min\{k:(1-\lambda_{k+1})f_k\geq2\}.
\]
Combining Theorem~\ref{thm:intro-block-formula} with the
expression obtained for the length of the lazy Fibonacci
game in \cite{AlbertiEtAlVOZG}, we obtain
\[
\begin{aligned}
L^{\max}(n)
&\ = \ \sum_{k=1}^{t}(F_{k+2}-k-2)\lambda_k
+\left\lfloor\frac{f_q^2}{4}\right\rfloor\\
&\quad+\sum_{k=q+1}^{t}(1-\lambda_{k+1})
\left\lfloor\frac{(f_k+1)^2}{4}\right\rfloor.
\end{aligned}
\]
If no such $q$ exists, only the first sum remains.
\end{remark}

\begin{proof}
By the definition of the longest algorithm, the game follows
the lazy Fibonacci game until the lazy Fibonacci decomposition
of $n$ is reached. Thus, the number of moves played up to this
point is precisely $L_{\mathrm{lazy}}(n)$.

It remains to determine the number of moves played after reaching
the lazy Fibonacci decomposition.

By Lemma~\ref{lem:single-block}, applying the longest algorithm
to a block of $\ell\geq2$ ones gives
\[
1^\ell0
\xrightarrow{\ell-1\text{ moves}}
1^{\ell-2}001
\xrightarrow{\ell-3\text{ moves}}
1^{\ell-4}00101
\longrightarrow\cdots.
\]
Each of these steps consists of one combining move followed
by the resulting splitting moves. Thus, the total number of
moves required to process a block of $\ell$ ones is
\[
\sum_{r=1}^{\lfloor\ell/2\rfloor}
(\ell-2r+1)
\ = \
\left\lfloor\frac{\ell^2}{4}\right\rfloor.
\]

Since the lazy Fibonacci decomposition contains no two
consecutive zeros, it consists of a single group of blocks
of ones.

If every $\ell_j=1$, then the lazy Fibonacci decomposition
is already the Zeckendorf decomposition, and hence
\[
L^{\max}(n)
\ = \
L_{\mathrm{lazy}}(n).
\]

Otherwise, let $p$ be the first index for which $\ell_p\geq2$.
By Lemma~\ref{lem:single-group}, the longest algorithm
processes the block $1^{\ell_p}$ and then successively
processes each subsequent block after enlarging it by one coin:
\[
\begin{aligned}
1^{\ell_p}0\,1^{\ell_{p+1}}0\cdots0\,1^{\ell_s}0
&\longrightarrow
\widehat Z_{\ell_p}1^{\ell_{p+1}+1}0
\cdots0\,1^{\ell_s}0\\
&\longrightarrow
\widehat Z_{\ell_p}
\widehat Z_{\ell_{p+1}+1}
1^{\ell_{p+2}+1}0\cdots0\,1^{\ell_s}0\\
&\hspace{1cm}\vdots\\
&\longrightarrow
\widehat Z_{\ell_p}
\widehat Z_{\ell_{p+1}+1}\cdots
Z_{\ell_s+1}.
\end{aligned}
\]

Thus, the first eligible block contributes
\[
\left\lfloor\frac{\ell_p^2}{4}\right\rfloor
\]
moves, while each subsequent block contributes
\[
\left\lfloor\frac{(\ell_j+1)^2}{4}\right\rfloor,
\qquad j>p.
\]

Adding these contributions to the length of the lazy Fibonacci
game gives
\[
L^{\max}(n)
\ = \
L_{\mathrm{lazy}}(n)
+
\left\lfloor\frac{\ell_p^2}{4}\right\rfloor
+
\sum_{j=p+1}^{s}
\left\lfloor\frac{(\ell_j+1)^2}{4}\right\rfloor,
\]
as claimed.
\end{proof}

\begingroup
\theoremstyle{plain}
\newtheorem*{restatedcor}{Corollary \ref{cor:longest-combining-vector}}
\begin{restatedcor}[Combining vector of the longest game]
Using the notation of Theorem~\ref{thm:intro-block-formula},
the combining vector of any longest Zeckendorf game on $n$
is given by
\[
\mathrm{MC}_1
\ = \
n-\sum_{j=1}^{s}\ell_j.
\]
If every $\ell_j=1$, then $\mathrm{MC}_i=0$ for all $i\geq2$.
Otherwise, letting
\[
p \ = \ \min\{j:\ell_j\geq2\},
\]
we have
\[
\mathrm{MC}_{a_p+1}
\ = \
\left\lfloor\frac{\ell_p}{2}\right\rfloor,
\qquad
\mathrm{MC}_{a_j}
\ = \
\left\lceil\frac{\ell_j}{2}\right\rceil
\quad (j>p),
\]
where
\[
a_j
\ = \
1+\varepsilon+\sum_{k=1}^{j-1}(\ell_k+1).
\]
All remaining $\mathrm{MC}_i$, for $i\geq2$, are zero.
\end{restatedcor}
\endgroup

\begin{proof}
By Theorem~\ref{thm:intro-longest-uniqueness}, it suffices
to determine the combining vector of the game obtained by
applying the longest algorithm.

From the proof of Theorem~\ref{thm:intro-block-formula},
processing a block of $\ell$ ones beginning at index $a$
requires precisely $\lfloor\ell/2\rfloor$ combining moves
$C_{a+1}$. Since every block after the first eligible block
is enlarged by one coin to its left, we obtain
\[
\mathrm{MC}_{a_p+1}
\ = \
\left\lfloor\frac{\ell_p}{2}\right\rfloor,
\qquad
\mathrm{MC}_{a_j}
\ = \
\left\lfloor\frac{\ell_j+1}{2}\right\rfloor
\ = \
\left\lceil\frac{\ell_j}{2}\right\rceil
\quad (j>p),
\]
with all remaining $\mathrm{MC}_i$, for $i\geq2$, equal to
zero. If no such $p$ exists, no combining move $C_i$ with
$i\geq2$ occurs.

Finally, before reaching the lazy Fibonacci decomposition,
the longest algorithm plays only splitting moves and $C_1$.
Since only the latter decreases the number of coins, we have
\[
\mathrm{MC}_1
\ = \
n-\sum_{j=1}^{s}\ell_j,
\]
as claimed.
\end{proof}

\begin{example}
Consider $n = 16$. Since $16 = F_1 + F_2 + F_4 + F_5 = 1 + 2 + 5 + 8$, the lazy Fibonacci decomposition of $16$ is the binary word $11011$, which has $\varepsilon = 0$, $s = 2$, and block lengths $\ell_1 = 2$, $\ell_2 = 2$. Using the formula $L_{\mathrm{lazy}}(n) = \sum_{j=1}^{t}(F_{j+2}-j-2)\lambda_j$ from \cite{AlbertiEtAlVOZG}, Phase~1 (the lazy Fibonacci game) reaches the state $11011$ in
\[
L_{\mathrm{lazy}}(16) \ = \ (F_3 - 3) + (F_4 - 4) + (F_6 - 6) + (F_7 - 7) \ = \ 0 + 1 + 7 + 14 \ = \ 22
\]
moves. In Phase~2, the longest algorithm processes the first block $1^2$ (at indices $1,2$) via $C_2$, yielding $00111$ and enlarging the second block to length $\ell_2 + 1 = 3$ (at indices $3,4,5$). It then resolves this enlarged block in two moves:
\[
110110 \xrightarrow{\ C_2\ } 001110 \xrightarrow{\ C_4\ } 000020 \xrightarrow{\ S_5\ } 001001,
\]
terminating at the Zeckendorf decomposition $F_3 + F_6 = 3 + 13 = 16$. In agreement with Theorem~\ref{thm:intro-block-formula} (with $p = 1$), the maximum game length is
\[
L^{\max}(16) \ = \ 22 + \left\lfloor\frac{2^2}{4}\right\rfloor + \left\lfloor\frac{(2+1)^2}{4}\right\rfloor \ = \ 22 + 1 + 2 \ = \ 25.
\]
Similarly, Corollary~\ref{cor:longest-combining-vector} gives $a_1 = 1$, $a_2 = 4$, $\mathrm{MC}_1 = 16 - 4 = 12$, $\mathrm{MC}_2 = \lfloor 2/2 \rfloor = 1$, $\mathrm{MC}_4 = \lceil 2/2 \rceil = 1$, and $\mathrm{MC}_i = 0$ for all other $i \ge 2$, matching the moves played above.
\end{example}

\section{Concluding Remarks}

Our results complete the structural picture of extremal plays in the classical Zeckendorf game: just as every shortest game has a unique multiset of moves determined by the greedy Zeckendorf decomposition \cite{BairdSmith2020TheZeckGame, CheighEtAl2025}, every longest game has a unique multiset of moves determined by the dual lazy Fibonacci decomposition.

Several natural questions remain open. First, Theorem~\ref{thm:intro-block-formula} provides an exact expression for $L^{\max}(n)$ in terms of the block structure of the lazy decomposition, which opens the door to analyzing the fine asymptotic and statistical behavior of $L^{\max}(n)$---for instance, determining the limiting distribution of $L^{\max}(n) - L_{\mathrm{lazy}}(n)$ or sharpening the asymptotic bounds on $L^{\max}(n)/n$ from \cite{CusenzaEtAl2022}. Second, it would be interesting to investigate whether the uniqueness of the longest-game combining vector and its two-phase factorization through a lazy decomposition extend to the Generalized Zeckendorf Game on positive linear recurrence sequences \cite{BairdSmith2019TheGen}, or to multi-branch settings such as the $m$-branch Zeckendorf game of \cite{AlbertiEtAlVOZG}.

\appendix

\section{The longest algorithm on blocks and groups of ones}
\label{app:longest-algorithm}

\begin{proof}[Proof of Lemma~\ref{lem:single-block}]
Suppose that the block begins at index $a$. For $\ell\geq3$,
the longest algorithm first plays $C_{a+1}$ and then exhausts
the resulting splitting moves:
\[
\begin{aligned}
1^\ell0
&\xrightarrow{C_{a+1}}
0021^{\ell-3}0\\
&\xrightarrow{S_{a+2}}
10021^{\ell-4}0\\
&\xrightarrow{S_{a+3}}
110021^{\ell-5}0\\
&\hspace{1cm}\vdots\\
&\xrightarrow{S_{a+\ell-1}}
1^{\ell-2}001.
\end{aligned}
\]
Here, the intermediate splitting steps are included only
when their indices do not exceed $a+\ell-1$.

For $\ell=2$, the same transition is obtained by a single
combining move:
\[
110\xrightarrow{C_{a+1}}001.
\]

Thus, each application reduces the remaining block of ones
by two and consists of one combining move followed by
$\ell-2$ splitting moves. Repeating this procedure gives
\[
1^\ell0
\longrightarrow
1^{\ell-2}001
\longrightarrow
1^{\ell-4}00101
\longrightarrow\cdots.
\]

The process terminates when the remaining block contains
at most one coin. Hence, for $r\geq1$,
\[
Z_{2r} \ = \ 00(10)^{r-1}1,
\qquad
Z_{2r+1} \ = \ 100(10)^{r-1}1.\qedhere
\]
\end{proof}

\begin{proof}[Proof of Lemma~\ref{lem:single-group}]
By Lemma~\ref{lem:single-block}, processing a block of
$r\geq2$ ones followed by a block of $t\geq1$ ones gives
\[
\begin{aligned}
1^r0\,1^t0
&\longrightarrow Z_r1^t0\\
&\ = \ \widehat Z_r1^{t+1}0.
\end{aligned}
\]
Thus, processing one block increases the length of the
following block by one.

Starting with the first eligible block, we obtain
\[
\begin{aligned}
&W\,1^{\ell_p}0\,1^{\ell_{p+1}}0\cdots1^{\ell_s}00\\
&\longrightarrow
W\,\widehat Z_{\ell_p}1^{\ell_{p+1}+1}0
\cdots1^{\ell_s}00.
\end{aligned}
\]

Since every subsequent block is enlarged by one coin,
its length is at least two. Repeatedly applying the same
transition therefore gives
\[
W\,\widehat Z_{\ell_p}
\widehat Z_{\ell_{p+1}+1}\cdots
\widehat Z_{\ell_{s-1}+1}Z_{\ell_s+1}0.
\]

If $p=s$, only the final block is processed, giving
\[
W\,1^{\ell_p}00
\longrightarrow
W\,Z_{\ell_p}0.
\]

Finally, if every $\ell_j=1$, there are neither adjacent
ones nor boxes containing two coins. Hence, no legal move
is available in the group.
\end{proof}

\section*{Acknowledgements}
We thank the following institutions and funding bodies for
their support: the National Science Foundation
(NSF Grant DMS2241623), Williams College, the Finnerty Fund,
Emmanuel College, University of Cambridge, and the
University of Michigan.

During the preparation of this manuscript, the authors used
ChatGPT (OpenAI, GPT-6.2) to assist with computational aspects
of the proofs, numerical verification, and improvements to
the exposition and \LaTeX{} formatting. The authors have
reviewed the terms of use of the AI tool and confirmed its
suitability for publication. The authors have verified the
originality and accuracy of the manuscript and take full
responsibility for its mathematical results, references,
and overall content.

\section*{Disclosure statement}
No conflict of interest has been reported by the authors.


\medskip
\noindent MSC2020: 11B39, 91A46

\end{document}